\documentclass[11pt,reqno]{amsart}
\usepackage[a4paper,textwidth=6.18in,textheight=9.30in,centering]{geometry}
\usepackage{amsmath,amssymb,microtype}
\usepackage{tikz}
\definecolor{ink}{HTML}{174D68}
\usepackage{bookmark}
\numberwithin{equation}{section}
\newtheorem{theorem}{Theorem}[section]
\newtheorem{corollary}[theorem]{Corollary}
\newtheorem{proposition}[theorem]{Proposition}
\newtheorem{lemma}[theorem]{Lemma}
\theoremstyle{remark}
\newtheorem{example}[theorem]{Example}
\newcommand{\Z}{\mathbb Z}
\newcommand{\R}{\mathbb R}

\newcommand{\V}{\mathcal V}
\newcommand{\D}{\mathcal D}
\newcommand{\E}{\mathcal E}
\newcommand{\T}{\mathcal T}
\newcommand{\tht}{\vartheta}
\newcommand{\dd}{\,\mathrm d}

\DeclareMathOperator{\osc}{osc}

\title[Rigidity of flat vertex-scaling hexagonal triangulation]{Rigidity of flat vertex-scaling metric on hexagonal triangulation}

\author{Bobo Hua}
\address{School of Mathematical Sciences, LMNS, Fudan University,
Shanghai 200433, China}
\email{bobohua@fudan.edu.cn}
\author{Puchun Zhou}
\address{Mathematical Institute, University of Oxford,
Oxford OX2 6GG, United Kingdom}
\email{puchun.zhou@maths.ox.ac.uk}

\date{}

\begin{document}
\begin{abstract}
We prove the conjecture of Wu, Gu and Sun \cite{WGS} that every flat vertex
scaling of the hexagonal triangulation has an affine logarithmic
scale factor. 
% The classification holds for any translation-invariant
% Euclidean reference metric with nondegenerate faces. 
We allow collapsed faces after scaling and impose
no Delaunay condition. 
The key techniques are second order difference estimate for the solution and the energy method.
% On a flat lattice box of radius $N$
% the sum of squared second differences of the logarithmic scale factor
% in the concentric box of radius $\sqrt N$ is at most $C/\log N$,
% where $C$ depends only on the shape of the reference triangle.
% Although two nonsimilar collapsed triangles may have the same angles,
% the angle variation controls a logarithmic form of the triangle
% inequalities. We use this control on translates of faces of both
% orientations to obtain a contraction for second differences.
\end{abstract}
\maketitle

\section{Introduction}\label{sec:intro}

%\red{Add some references on vertex-scalings.}
Vertex scaling on {a triangulated surface}, as a discrete counterpart of the conformal transformation on metrics, was first introduced by Luo in \cite{Luo04}.
Wu, Gu and Sun \cite{WGS} constructed a two-parameter family of flat
metrics on the hexagonal triangulation, whose logarithmic scale factors are affine.
%Up to an overall change of scale, the two parameters are the increments
%of the logarithmic scale factor along the lattice generators.
{They \cite[Conjecture~1]{WGS}} conjectured that 
{``a hexagonally triangulated flat plane is conformal to the regular
one if and only if the PL conformal factor is linear".}
% flatness alone forces these increments to be
% constant. 
See also Dai, Ge and Ma \cite[Conjecture~1.1]{DGM}.

We prove the conjecture for arbitrary translation-invariant Euclidean
reference metrics. Our estimate on finite patches bounds the variation of
the increments even when some of the triangles collapse.

\subsection{The classification}
Write $\Lambda=\Z e_1+\Z e_2$ and set
\[
 \D=\{e_1,e_2\},\qquad
 \V=\{\pm e_1,\pm e_2,\pm(e_2-e_1)\}.
\]
The triangular lattice $\T$ has vertex set $\Lambda$, edge steps in $\V$
and faces $v+\sigma$, where $v\in\Lambda$ and
\begin{equation}\label{eq:faces}
 \sigma\in\{\sigma_+,\sigma_-\},\qquad
 \sigma_+=\{0,e_1,e_2\},\quad
 \sigma_-=\{e_1+e_2,e_2,e_1\},
\end{equation}
which is called the hexagonal triangulation.
Assign lengths $L_1,L_2,L_3>0$ to the three unoriented edge directions
$e_1,e_2,e_2-e_1$, respectively. We assume throughout that these lengths
satisfy the strict triangle inequalities. The resulting reference metric
$\ell^0$ is flat and translation invariant.

A \emph{vertex scaling} \cite{Luo04} changes the
lengths on this fixed triangulation by a function $w\colon\Lambda\to\R$.
In the convention of Luo, Sun and Wu \cite[Definition~1.1]{LSW},
\begin{equation}\label{eq:scaling}
                  \ell_{ij}=e^{w(i)+w(j)}\ell^0_{ij}.
\end{equation} 
This transformation preserves the length cross
ratios. For example, in the two faces $ijk$ and $ijm$, all four vertex
factors cancel in $\ell_{im}\ell_{jk}/(\ell_{mj}\ell_{ki})$.
Springborn, Schr\"oder and Pinkall \cite{SSP} characterized discrete conformal equivalence
of triangle meshes by these ratios.
We call $w$ \emph{admissible} if the three lengths on every face satisfy
the weak triangle inequalities{, i.e. allowing some equality among them}. At equality the angle opposite the longest
side is $\pi$ and the other two angles are zero, see, e.g.,
\cite{LSW}. We call such a face \emph{collapsed}.
The scaling is \emph{flat} if the sum $\Theta(v)$ of the six incident
angles equals $2\pi$ at every interior vertex.

{The following is our main result, solving the conjecture of Wu, Gu and Sun \cite[Conjecture~1]{WGS}.}
\begin{theorem}\label{thm:class}
An admissible vertex scaling of $\T$ is flat if and only if
\begin{equation}\label{eq:affine}
                w(me_1+ne_2)=c+\alpha m+\beta n,\qquad
                c,\alpha,\beta\in\R .
\end{equation}
\end{theorem}

For an affine factor, translation by $me_1+ne_2$ multiplies every
length by $e^{2(\alpha m+\beta n)}$. Thus there are at most two
similarity classes of faces, one for each orientation. The permissible
slopes $(\alpha,\beta)$ are exactly those for which both triples
\begin{equation}\label{eq:slopes}
 (L_3,L_2e^{-\alpha},L_1e^{-\beta})
 \quad\text{and}\quad
 (L_3,L_2e^{\alpha},L_1e^{\beta})
\end{equation}
satisfy the triangle inequalities. The constant $c$ accounts for a
common change of scale. Taking $L_1=L_2=L_3=1$ and strict inequalities
in \eqref{eq:slopes} gives the original conjecture \cite{WGS,DGM}.

This similarity property also occurs in the Doyle spirals in circle packing theory, called Doyle's conjecture, see  \cite{Rodin93,callahan_Phd,BDS,circlepattern_square,Stephenson_intro,MR2963949}, where for tangent circles of
radii $r_i,r_j$ the distance between centers is $r_i+r_j$.
Hua and Zhou \cite{HZ26,HZ} proved that $\log r$ is affine for every
locally univalent Euclidean circle packing of the hexagonal triangulation, and gave affirmative answer to the conjecture.
%\red{B\"ucking \cite{Bucking} studied generalized Doyle spirals on conformally
%equivalent triangular lattices. Delete?}

\subsection{An interior estimate}
For $x=me_1+ne_2$ write $|x|=\max\{|m|,|n|\}$ and let
$Q_R=\{x\in\Lambda:|x|\le R\}$. A box carries its induced subcomplex.
Write $D_df(x)=f(x+d)-f(x)$ and put
\[
             P(x)=\max_{d\in\D,\,e\in\V}|D_eD_dw(x)|.
\]
The estimate below is uniform in the boundary data and the scaled angles.

\begin{theorem}[Interior estimate]\label{thm:quant}
Let $N\ge8$ be an integer. Suppose that $w$ is admissible on $Q_N$ and
flat at every vertex of $Q_{N-1}$. Then
\begin{equation}\label{eq:quant}
             \sum_{x\in Q_{\sqrt N}}P(x)^2\le \frac{C}{\log N},
\end{equation}
where $C$ depends only on the shape of the reference triangle.
In particular, for
$d\in\D$ and $e\in\V,$ $$|D_eD_dw(0)|\le C^{1/2}(\log N)^{-1/2}.$$ 
\end{theorem}

\begin{proof}[Proof of Theorem~\ref{thm:class} assuming Theorem~\ref{thm:quant}]
Fix $x\in\Lambda$. Translation invariance allows us to apply
\eqref{eq:quant} on $x+Q_N$ with the same constant for all $N$.
Letting $N\to\infty$ gives $P(x)=0$. Thus each $D_dw$ has equal
values at adjacent vertices and is constant on $\Lambda$.
Summing along the two coordinate directions gives \eqref{eq:affine}.

Conversely, suppose $w$ is affine. As in
\cite[Proposition~3.4]{LSW}, the faces
$(x-i)+\sigma$, $i\in\sigma$, are similar by translation. Their angles
at $x$ comprise all three angles of $\sigma$. Each orientation thus
contributes $\pi$, even at collapse. 

% This argument requires no Delaunay
% hypothesis.

To check the slope condition, divide the lengths of $ijk$ by
$e^{w(i)+w(j)+w(k)}$. The side opposite $i$ becomes
$\ell^0_{jk}e^{-w(i)}$. In the vertex orders of \eqref{eq:faces}, the
resulting triples for $\sigma_+$ and $\sigma_-$ are the two triples
in \eqref{eq:slopes} multiplied by $e^{-c}$ and
$e^{-c-\alpha-\beta}$, respectively.
\end{proof}

\subsection{Rigidity on the plane}
An interior edge is \emph{Delaunay} if its two opposite angles sum to
at most $\pi$. In the reference metric these angles are equal, so the
triangulation is Delaunay precisely when the reference triangle is
nonobtuse.

For the regular reference lattice, Wu, Gu and Sun \cite{WGS} proved
that $w$ is constant if the scaled metric is flat and complete and its
angles are bounded above by $\pi/2-\varepsilon$ for some $\varepsilon>0$.
Dai, Ge and Ma \cite[Theorems~1.3 and~1.4]{DGM} recalled this
result and proved constancy under the Delaunay condition in place of
uniform acuteness, allowing generalized metrics. Luo, Sun and Wu
\cite[Theorem~4.3]{LSW} allowed any lattice Delaunay
triangulation as reference. They proved constancy for flat generalized
Delaunay metrics that are embeddable. In their sense, the development
on each finite simply connected subcomplex is a uniform limit of
embedded developments \cite[Definition~4.1]{LSW}. For general triangulations, consider a geodesic triangulation of the
plane and a discretely conformal geodesic embedding into the plane.
Wu \cite{Wu22} proved rigidity up to scale if both are uniformly acute.
Dai and Wu \cite{DW} assume a uniform positive lower angle bound for
both, a uniformly Delaunay source and a Delaunay target. Here uniformly
Delaunay means that opposite angles sum to at most $\pi-\varepsilon$
for some fixed $\varepsilon>0$. See also \cite{Dai22}.

We remark that Theorem~\ref{thm:class} also classifies the incomplete
flat metrics on the hexagonal triangulation. 
% Completeness forces the slope to vanish when every face
% is nondegenerate. 
Moreover, we can even handle the non-Delaunay case. Note that a flat scaling can
violate the Delaunay condition even on the equilateral lattice.

\begin{example}\label{ex:collapse}
On the equilateral lattice let $w(me_1+ne_2)=-m\log t$, $1<t\le2$.
The two triples in \eqref{eq:slopes} are $(1,t,1)$ and $(1,t^{-1},1)$.
At $t=2$ all faces of the first orientation collapse. Across an edge
parallel to $e_2$ the opposite angles are then $\pi$ and the positive
angle opposite the side of length $1/2$ in the second triple.
By continuity their sum remains greater than $\pi$ for $t<2$ close
to $2$, when every face is nondegenerate.
\end{example}

%\subsection{Vertex scaling and discrete conformality}

% Gu, Luo, Sun and Wu \cite{GLSW}
% allow changes of Delaunay triangulation that preserve the intrinsic
% metric. In this discrete conformal class on a closed connected marked
% surface, prescribed curvatures below $2\pi$ satisfying Gauss--Bonnet
% determine a metric up to scale and an isometry homotopic to the
% identity. Springborn \cite{Spr} gave a variational proof using ideal
% hyperbolic polyhedra. 
% Here we keep the edges fixed throughout, so we
% can compare each face with all its translates.

Planar rigidity enters the proof of convergence to the Riemann mapping
in Luo, Sun and Wu \cite[Theorem~1.2]{LSW}. On acute triangular
lattices B\"ucking \cite{Buc18} proved $C^\infty$ convergence for discrete
approximations of conformal maps. For convergence of discrete
uniformizations on closed surfaces, see Wu and Zhu \cite{WZ} in positive
genus and Luo, Wu and Zhu \cite{LWZ} in genus zero.

% The local rigidity condition in Glickenstein and Sidbury
% \cite{GS} asks that a ratio of neighboring scales tend
% to one at the center of large combinatorial disks. For a change from
% $\ell^0$ to \eqref{eq:scaling}, their parameters are $0$ and $2w$,
% so the ratio along $d$ is $e^{2D_dw}$. An affine solution may have
% $D_dw$ constant and nonzero. Theorem~\ref{thm:quant} bounds the
% variation of $D_dw$.

\subsection{Idea of the proof}
We compare $w$ with its translates, as in \cite{WGS}. Differences of
logarithmic radii play a similar role for circle packings \cite{HZ24,HZ26,HZ}.
For flat Delaunay metrics the increments satisfy a maximum principle
\cite[Theorem~3.1 and Lemma~4.4]{LSW}. See \cite{LXZ} for an extension
to weighted Delaunay metrics. On a non-Delaunay edge between ordinary
triangles the cotangent weight is negative, which is the main difficulty for loss of the ellipticity in  previous studies. We pair each angle change
with the change in the logarithm of the opposite side, which produces the key energy in the argument. Convexity of
the potential of Bobenko, Pinkall and Springborn \cite{BPS} makes
the sum of these products nonnegative on each face. 

Nonsimilar collapsed triangles can have identical angles. For sides
$s_i,s_j,s_k$ near $s_i=s_j+s_k$, the pairing controls the change of
$\log((s_j+s_k)/s_i)$.
Its derivative relates two edge differences with a coefficient
strictly less than one. To use this relation on a prescribed edge,
we sum over both orientations, pairing neighboring scale ratios with
their reciprocals. The strict triangle inequalities of the reference
metric give a suitable corner nearby (Lemma~\ref{lem:direction}).
Following it under translations gives Proposition~\ref{prop:contraction}.

In the sum of face energies against a cutoff, the angle sums at
vertices cancel the interior terms, which is a discrete analog of elliptic estimate in PDEs. Summation by parts moves the
difference off the angles, so their bound by $\pi$ suffices. The
contraction then bounds the square of the interior energy by the
energy of a surrounding annulus up to an exponentially small error.
Summing over scales yields \eqref{eq:quant}.

\section{Angle variation near a collapsed triangle}\label{sec:triangle}

\subsection{The energy of a face and its translate}
Fix a patch as in Theorem~\ref{thm:quant}. Constants $C,c>0$ may
change from line to line and depend only on the shape of the reference
triangle. We use the normalization of the sides in the proof of
Theorem~\ref{thm:class} and put
\[
           u=-w,\qquad X=e^u,\qquad h_d=D_du,\quad d\in\D.
\]
We seek a bound on $$P(x)=\max_{d\in\D,e\in\V}|D_eh_d(x)|.$$

The ratio lemma of Luo, Sun and Wu
\cite[Lemma~3.3]{LSW} gives
\begin{equation}\label{eq:edge}
             |u(x)-u(y)|\le M
           \quad\text{for adjacent }x,y\in Q_{N-1}.
\end{equation}
Indeed, take the star centered at $x$ and let $z$ immediately precede
$y$ in the cyclic order of its neighbors. The reference star is flat,
all six faces of the scaled star are admissible, and $\Theta(x)=2\pi$.
The cited lemma bounds
\[
              \frac{\ell_{xz}}{\ell_{zy}}
       =\frac{\ell^0_{xz}}{\ell^0_{zy}}\, e^{w(x)-w(y)}
\]
from above. Centering the star at $y$ gives the reverse bound for
$w(x)-w(y)$. After a common rescaling of the reference lengths we can
take $\max_i L_i=1$. The reference stars are translates of one another,
so the same $M$ works throughout the patch.

Call $v$ the \emph{anchor} of the face $v+\sigma$ in \eqref{eq:faces}.
For $i\in\sigma$ write $b_{\sigma,i}$ for the reference length opposite
the corner $v+i$. The triple
\[
          s_\sigma(v)=(s_{\sigma,i}(v))_{i\in\sigma},\qquad
          s_{\sigma,i}(v)=b_{\sigma,i} X(v+i)
\]
is proportional to the scaled sides. By \eqref{eq:edge}, every ratio
of two of these sides is bounded above, for faces in $Q_{N-1}$, by
\begin{equation}\label{eq:K}
                    K=e^M\frac{\max_i L_i}{\min_i L_i}.
\end{equation}

For an admissible triple $s$, let $\tht_i(s)$ be the angle opposite
$s_i$. We will interpolate linearly in the logarithms of the sides.
This interpolation may violate a triangle inequality, so we extend the
angles to \emph{all positive triples} by setting
$\tht_i=\pi$, $\tht_j=\tht_k=0$ whenever $s_i\ge s_j+s_k$.
The extension is continuous. For two positive triples define
\begin{equation}\label{eq:pair}
 \E(s,s')=(\log s'-\log s)\cdot\big(\tht(s')-\tht(s)\big),
\end{equation}
with logarithms taken componentwise. Scaling either triple adds a
constant vector to the first factor and leaves the pairing unchanged,
since $\sum_i\tht_i=\pi$. Bobenko, Pinkall and Springborn
\cite[Propositions~4.2.1 and~4.2.5]{BPS} showed that
$z\mapsto\tht(e^z)$ is the gradient of a convex $C^1$ function on
$\R^3$. Monotonicity of the gradient gives $\E(s,s')\ge0$.

The angle at $v+i$ is $\theta_{\sigma,i}(v)=\tht_i(s_\sigma(v))$.
Translation by $d$ changes $\log s_{\sigma,i}(v)$ by exactly
$h_d(v+i)$, since $b_{\sigma,i}$ is independent of $v$. Summing
\eqref{eq:pair} over the two orientations and $d\in\D$ gives
\begin{align}
 E(v)&=\sum_{\sigma,d}
      \E\big(s_\sigma(v),s_\sigma(v+d)\big) \notag\\
     &=\sum_{\sigma,d}\sum_{i\in\sigma}
                 h_d(v+i)\,D_d\theta_{\sigma,i}(v).
 \label{eq:energy}
\end{align}
Each of the four pairings is bounded by $E(v)$. In the second line,
$h_d(v+i)$ depends only on the vertex and the step, so we can sum the
angle differences around a vertex.
The energy is defined on $Q_{N-2}$, and
\begin{equation}\label{eq:bounds}
   0\le E(v)\le C,\qquad P(v)\le 2M, \qquad v\in Q_{N-3}
\end{equation}
by \eqref{eq:edge} and the bound on the angles.

\subsection{What the energy controls}
The collapsed triples $(2,1,1)$ and $(3,1,2)$ have the same angles.
Their energy is zero although their side ratios differ. At the midpoint
of the segment in logarithmic coordinates the sides are
$(\sqrt6,1,\sqrt2)$, with $\sqrt6>1+\sqrt2$. In particular, even a
comparison of two admissible triples may pass outside the set of triangles.

In this example both endpoints satisfy the same triangle inequality
with equality. For distinct $i,j,k$ define the \emph{gap} at $i$ by
\[
                   g_i(s)=\log\frac{s_j+s_k}{s_i}.
\]
The next estimate controls the variation of $g_i$ near $g_i=0$.
Its coefficient involves the other two gaps, which remain positive
when $s_i=s_j+s_k$.

For two positive triples $s,s'$ put
\[
       \log s(t)=\log s+t\xi,\qquad \xi=\log s'-\log s,\quad 0\le t\le1.
\]
Write $g_i(t)=g_i(s(t))$ and let $I$ consist of the $t\in(0,1)$ for
which all three triangle inequalities are strict.

\begin{lemma}\label{lem:gap}
For $t\in I$ and any permutation $i,j,k$ of the three indices,
\begin{equation}\label{eq:gap}
 B(t):=\xi\cdot\frac{\mathrm d}{\mathrm dt}\tht(s(t))
  \ \ge\ (e^{g_j(t)}-1)(e^{g_k(t)}-1)\dot g_i(t)^2
  \ \ge\ g_j(t)g_k(t)\dot g_i(t)^2.
\end{equation}
Moreover, $\int_I B(t)\dd t\le\E(s,s')$.
\end{lemma}

\begin{proof}
Let $F$ be the convex potential in \cite{BPS}. The derivative of
$F(\log s+t\xi)$ is the continuous nondecreasing function
$t\mapsto\xi\cdot\tht(s(t))$. Its total increase is $\E(s,s')$.
On each compact interval in $I$ the increase equals the integral of
$B$. Summing over finitely many disjoint such intervals and taking the
supremum gives the integral bound. This argument uses no differentiability
of the angles at a collapsed triangle.

For $t\in I$ divide the sides by $s_i(t)$ and write the normalized
triple in the order $i,j,k$ as $(1,x,y)$. Let $A$ be its area and
$\gamma$ the angle opposite the side of length $1$. Since the angle sum
is constant, subtracting $\xi_i$ from all components of $\xi$ in
$B(t)$ leaves the two terms
\[
                 B(t)=\frac{\dot x}{x}\dot\tht_j+
                       \frac{\dot y}{y}\dot\tht_k.
\]
In these coordinates the angle variation formula
\cite[Theorem~2.1]{Luo04}, \cite[Proposition~4.2.3]{BPS}
reads
\[
 \begin{pmatrix}\dot\tht_j\\ \dot\tht_k\end{pmatrix}
 =\frac1{2A}\begin{pmatrix}x^2&-xy\cos\gamma\\
                          -xy\cos\gamma&y^2\end{pmatrix}
    \begin{pmatrix}\dot x/x\\ \dot y/y\end{pmatrix}.
\]
Here the variables are logarithms of opposite sides, accounting for the
sign change from the vertex variables in \cite{Luo04}. Thus
\begin{align*}
 B(t)&=\frac{\dot x^2+\dot y^2-2\cos\gamma\,\dot x\dot y}{2A}\\
     &=\frac{(1-\cos\gamma)(\dot x+\dot y)^2
                   +(1+\cos\gamma)(\dot x-\dot y)^2}{4A}.
\end{align*}
The first square measures precisely the variation we need, since
$g_i=\log(x+y)$. Dropping the second square and using
$8A=4xy\sin\gamma\le (x+y)^2$ gives
\[
 B(t)\ge\frac{(1-\cos\gamma)(x+y)^2}{4A}\dot g_i^2
       \ge 2(1-\cos\gamma)\dot g_i^2 .
\]
By the cosine law,
\[
 2(1-\cos\gamma)=\frac{(1+y-x)(1+x-y)}{xy}
                  =(e^{g_j}-1)(e^{g_k}-1).
\]
Both $g_j$ and $g_k$ are positive on $I$, so $e^a-1\ge a$ proves
\eqref{eq:gap}.
\end{proof}

We will use the estimate in two ways. To carry a lower bound on a gap
from one face to the next, we need only its values below a threshold.
Once two gaps have lower bounds, we can estimate the full change of
the third between the endpoints.

\begin{lemma}\label{lem:clip}
Suppose $s,s'$ are admissible and all ratios of sides in each triple
are at most $K$. Let $0<2\delta\le\log(1+1/K)$ and define
$T_i(t)=\min\{2\delta,\max\{0,g_i(t)\}\}$. Then
\begin{equation}\label{eq:clip}
              \osc_{[0,1]} T_i\le \frac{\sqrt{\E(s,s')}}{2\delta}.
\end{equation}
If $g_j(t),g_k(t)\ge\delta$ for every $t\in[0,1]$, then
\begin{equation}\label{eq:full}
              |g_i(1)-g_i(0)|\le\frac{\sqrt{\E(s,s')}}{\delta}.
\end{equation}
\end{lemma}

\begin{proof}
The logarithms of the side ratios are affine in $t$, so the ratios stay
bounded by $K$ along the path.
If, for instance, $s_j(t)\ge s_i(t)$, then
$$\frac{s_j(t)+s_k(t)}{s_i(t)}\ge 1+\frac1K.$$ Thus $g_i(t)<2\delta$ forces
$s_i(t)$ to be the unique longest side. Applying the same observation
to the shorter sides gives $g_j(t),g_k(t)\ge2\delta$. In particular,
$0<g_i(t)<2\delta$ implies $t\in I$.
The Lipschitz function $T_i$ has zero derivative almost everywhere
outside this set. Lemma~\ref{lem:gap} gives
$$4\delta^2\int_0^1|\dot T_i|^2\dd t\le\E(s,s'),$$ proving
\eqref{eq:clip} by the Cauchy--Schwarz inequality.

If $g_j,g_k\ge\delta$ throughout, the only possible failure of a strict
inequality in $(0,1)$ is $g_i\le0$. Hence $g_i^+=\max\{g_i,0\}$ has
zero derivative almost everywhere off $I$. On $I$, we have
$B\ge\delta^2|\dot g_i|^2$. Integrating as above bounds the oscillation
of $g_i^+$ by $\sqrt{\E(s,s')}/\delta$. At both endpoints admissibility
gives $g_i^+=g_i$, proving \eqref{eq:full}.
\end{proof}

\section{A contraction for edge differences}\label{sec:contract}

The energy of one face need not control its side ratios. We use
faces in a box of fixed size to compare differences of $h_d$ on two
edges of a common triangle. Here flatness enters only through
\eqref{eq:edge}.

\begin{proposition}\label{prop:contraction}
There are an integer $r\ge2$ and constants $0<q<1$ and $C<\infty$,
depending only on the reference shape, such that
\begin{equation}\label{eq:contract}
 P(x)^2\le q\max_{y\in x+Q_1}P(y)^2
                +C\max_{v\in x+Q_r} E(v)
\end{equation}
whenever $x+Q_{r+2}\subset Q_{N-1}$.
\end{proposition}

To see which face to use, fix an edge $ij$ and a step $d\in\D$.
Compare an incident face $ijk$ with its translate by $d$. If $g_i$
has the same value on the two faces, then
\[
    e^{h_d(i)}=\frac{s_j}{s_j+s_k}\,e^{h_d(j)}
               +\frac{s_k}{s_j+s_k}\,e^{h_d(k)},
\]
where $s_i,s_j,s_k$ are the normalized sides of the first face.
This averaging identity suggests comparing the differences on $ij$
and $jk$. To estimate the error by \eqref{eq:full} we need lower bounds
for $g_j$ and $g_k$ along the interpolation. When the energy is
small, choosing the order of $i,j$ secures the first bound. To get
the second we must choose the face.

\subsection{Choosing the face orientation}
Label each corner by the unoriented direction of its opposite edge.
These three labels distinguish the corners even when reference lengths
coincide. We first find a face nearby with a lower bound for the gap
at the required label.

\begin{lemma}\label{lem:direction}
There exist $\delta>0$ and an integer $r\ge2$, depending only on the
reference shape, with $2\delta\le\log(1+1/K)$, such that the following
holds. For each of the three labels there is a face anchored in $x+Q_r$
whose gap at that label is at least $2\delta$, provided
$x+Q_{r+2}\subset Q_{N-1}$.
\end{lemma}

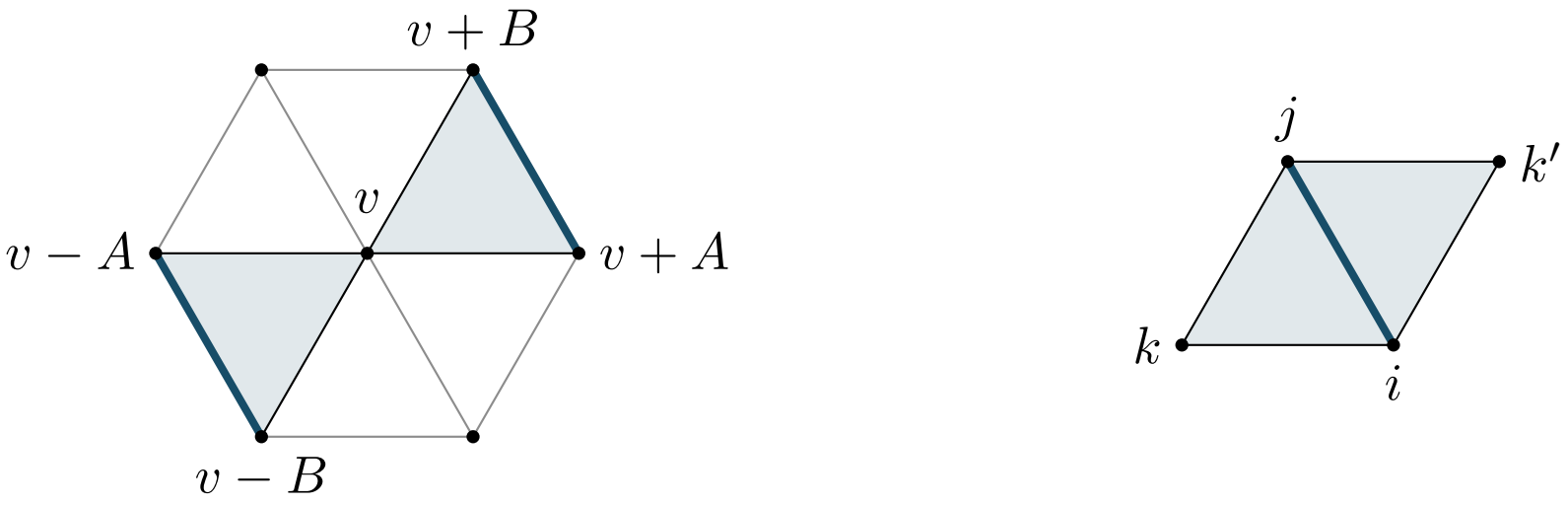
\begin{figure}[htbp]
\centering
\begin{tikzpicture}[x=1.42cm,y=1.42cm,font=\small,line join=round,line cap=round]
 \begin{scope}
 \coordinate (O) at (0,0);
 \coordinate (A) at (1,0);
 \coordinate (B) at (.5,.866);
 \coordinate (C) at (-.5,.866);
 \coordinate (D) at (-1,0);
 \coordinate (E) at (-.5,-.866);
 \coordinate (F) at (.5,-.866);
 \fill[ink!13] (O)--(A)--(B)--cycle;
 \fill[ink!13] (O)--(D)--(E)--cycle;
 \draw[black!45] (B)--(C)--(D) (A)--(F)--(E) (C)--(F);
 \draw (A)--(D) (B)--(E);
 \draw[ink,line width=1.5pt] (A)--(B) (D)--(E);
 \foreach \p in {A,B,C,D,E,F,O}\fill (\p) circle (1.25pt);
 \node at (0,.245) {$v$};
 \node[right] at (A) {$v+A$};
 \node[above] at (B) {$v+B$};
 \node[left] at (D) {$v-A$};
 \node[below] at (E) {$v-B$};
 \end{scope}
 \begin{scope}[shift={(3.85,-.433)}]
 \coordinate (K) at (0,0);
 \coordinate (I) at (1,0);
 \coordinate (J) at (.5,.866);
 \coordinate (P) at (1.5,.866);
 \fill[ink!13] (K)--(I)--(P)--(J)--cycle;
 \draw (K)--(I)--(P)--(J)--cycle;
 \draw[ink,line width=1.5pt] (I)--(J);
 \foreach \p in {I,J,K,P}\fill (\p) circle (1.25pt);
 \node[below] at (I) {$i$};
 \node[above] at (J) {$j$};
 \node[left] at (K) {$k$};
 \node[right] at (P) {$k'$};
 \end{scope}
\end{tikzpicture}
\caption{The same edge direction in the two orientations.
On the left the shaded faces give the two signs in
Lemma~\ref{lem:direction}. On the right the label of $ij$ occurs
at $k$ and $k'$. Exactly one of these two faces is a translate of the
face chosen in the lemma.}
\label{fig:faces}
\end{figure}

\begin{proof}
Translate $x$ to $0$. For every permutation $(a,b,c)$ of the reference
lengths we have $b<a+c$. Choose $\delta>0$ small enough that
$e^{2\delta}b<a+c$ for all three choices of $b$, as well as
$2\delta\le\log(1+1/K)$. Then choose $r\ge2$ so large that
\begin{equation}\label{eq:strict}
        e^{2\delta} b\,\#Q_{r-1} < (a+c)\,\#Q_{r-2}
\end{equation}
for each choice. This is possible since $\#Q_{r-2}/\#Q_{r-1}\to1,$ $r\to\infty.$

Fix a label with reference length $b$. There are steps $A,B\in\V$
such that the two faces with this label at $v$ are
$(v,v+A,v+B)$ and $(v,v-A,v-B)$, with respective opposite reference
lengths $(b,a,c)$ in both orderings (Figure~\ref{fig:faces}).
For $v\in Q_{r-1}$ their anchors lie in $Q_r$.
If every gap in question were smaller than $2\delta$, then
\[
       e^{2\delta} b >
        a\,\frac{X(v\pm A)}{X(v)}+c\,\frac{X(v\pm B)}{X(v)},
          \qquad v\in Q_{r-1}
\]
for both signs. In the sum over $v$ the two signs pair a ratio with
its reciprocal. In fact, for $D=A$ or $B$,
\[
 \sum_{v\in Q_{r-1}}\sum_{\varepsilon=\pm1}
           \frac{X(v+\varepsilon D)}{X(v)}
 \ge \sum_{v\in Q_{r-2}}
     \left(\frac{X(v+D)}{X(v)}+\frac{X(v)}{X(v+D)}\right)
 \ge 2\,\#Q_{r-2}.
\]
The second term in each pair comes from the negative step at $v+D$,
which lies in $Q_{r-1}$. Each summand is used at most once.
Multiplying by $a$ and $c$, respectively, and adding gives
$2e^{2\delta}b\,\#Q_{r-1}>2(a+c)\,\#Q_{r-2}$, contrary to
\eqref{eq:strict}.
\end{proof}

\subsection{Transferring the gap to an edge}
\begin{proof}[Proof of Proposition~\ref{prop:contraction}]
Work at $x=0$, with $r,\delta$ from Lemma~\ref{lem:direction}.
Set
\[
    H=\max_{Q_r}\sqrt{E},\qquad \rho=\frac{K}{1+K}<1.
\]
We first establish
\begin{equation}\label{eq:linearcontract}
                  P(0)\le \rho\max_{Q_1}P+CH.
\end{equation}
We can assume $(4r+1)H\le 2\delta^2$. Otherwise \eqref{eq:linearcontract}
follows from $P(0)\le2M$ after increasing $C$.

Fix an edge $ij$ through $0$ and a step $d\in\D$.
Lemma~\ref{lem:direction} gives a face with gap at least $2\delta$
at the label parallel to $ij$. Exactly one translate of that face
contains $ij$ (Figure~\ref{fig:faces}). Denote its third vertex by $k$.
Translation takes the chosen corner to $k$.

The two anchors lie in $Q_r$ and the second lies in $Q_1$.
Join them inside $Q_r$ by changing one coordinate at a time. This
takes at most $4r$ steps. At each step translate the whole face, keeping
track of the same corner. Each comparison has energy at most $H^2$
by \eqref{eq:energy}. For a negative step use $E$ at the arriving
anchor and the symmetry of $\E$.

Append one more step, from $ijk$ to its translate by $d$.
The truncated gap at the chosen corner of the initial face equals
$2\delta$. By \eqref{eq:clip} it varies by at most $H/(2\delta)$
during each of the at most $4r+1$ steps. Hence throughout the last
interpolation,
\[
               g_k(t)\ge 2\delta-\frac{(4r+1)H}{2\delta}
                         \ge\delta, \qquad 0\le t\le1.
\]
Relabel $i,j$ if necessary so that $s_i(0)\ge s_j(0)$ on $ijk$.
Then $g_j(0)\ge2\delta$, and \eqref{eq:clip} gives
$g_j(t)\ge\delta$ along that same interpolation.
We may therefore use \eqref{eq:full} at the remaining corner $i$ to get
\begin{equation}\label{eq:igap}
                    |g_i(1)-g_i(0)|\le H/\delta.
\end{equation}

For $\nu\in\{i,j,k\}$ we have
$s_\nu(t)=s_\nu(0)e^{t h_d(\nu)}$. Differentiating
$g_i=\log(s_j+s_k)-\log s_i$ gives 
$$\frac{s_jh_d(j)+s_kh_d(k)}{s_j+s_k}-h_d(i).$$ Subtracting
$h_d(j)$ inside the average isolates the desired difference,
\begin{equation}\label{eq:gapder}
 \dot g_i(t)=h_d(j)-h_d(i)
      +\frac{s_k(t)}{s_j(t)+s_k(t)}\big(h_d(k)-h_d(j)\big).
\end{equation}
Both endpoint ratios $s_k/s_j$ are at most $K$ by \eqref{eq:K}.
Their logarithmic interpolation has the same bound, so the coefficient
of $h_d(k)-h_d(j)$ is at most $\rho$. Both differences in
\eqref{eq:gapder} are independent of $t$. Integration and
\eqref{eq:igap} therefore give
\[
         |h_d(i)-h_d(j)|\le H/\delta+\rho |h_d(k)-h_d(j)|.
\]
Since $j\in Q_1$, the last difference is bounded by $P(j)$.
Maximizing over $ij$ and $d$ gives \eqref{eq:linearcontract}.
Squaring and applying Young's inequality with any fixed
$q\in(\rho^2,1)$ proves \eqref{eq:contract}.
\end{proof}

\subsection{Summing the contraction}
For a finite set $A\subset\Lambda$ let $A+Q_m$ be the union of $x+Q_m$
over $x\in A$. The exponential decay in \eqref{eq:contract} compensates
for the quadratic growth of the boxes in the iteration.

\begin{corollary}\label{cor:sum}
If $m\ge1$ is an integer and $A+Q_{m+r+2}\subset Q_{N-1}$, then
\begin{equation}\label{eq:sum}
 \sum_{x\in A}P(x)^2\le Cq^m\#A+C\sum_{v\in A+Q_{m+r}}E(v).
\end{equation}
\end{corollary}
\begin{proof}
Iterating \eqref{eq:contract} $m$ times and using \eqref{eq:bounds},
we obtain
\[
 P(x)^2\le 4M^2q^m+
             C\sum_{j=0}^{m-1}q^j\max_{v\in x+Q_{j+r}} E(v).
\]
Bound each maximum by a sum. For fixed $j$ each $E(v)$ is then counted
at most $(2j+2r+1)^2$ times as $x$ ranges over $A$.
All these boxes lie in $A+Q_{m+r}$, and the total multiplicity
with weights $q^j$ is bounded by the convergent series
$\sum_{j\ge0}q^j(2j+2r+1)^2$.
\end{proof}

\section{Decay of the energy on concentric boxes}\label{sec:annulus}

For $0\le R\le N-3$ write
\[
      S(R)=\sum_{v\in Q_R}E(v),\qquad
      A_R=\{x\in\Lambda:R/2\le |x|\le3R\}.
\]
Corollary~\ref{cor:sum} controls the sum of $P^2$ by the energy on a
larger set. Flatness allows us to reverse the estimate and bound $S(R)$
using only the values of $P$ on $A_R$.

\subsection{Cancellation at faces and vertices}
\begin{lemma}\label{lem:cutoff}
For integers $R\ge16$ with $4R+4\le N$,
\begin{equation}\label{eq:cutbound}
                   S(R)^2\le C\sum_{x\in A_R}P(x)^2.
\end{equation}
\end{lemma}

\begin{proof}
Identify $\Lambda$ with $\Z^2$ using its lattice coordinates. Choose
$\chi\in C^\infty_c(\R^2)$ with $0\le\chi\le1$, equal to one on
$[-1,1]^2$ and supported in $[-2,2]^2$. Put
$\eta(v)=\chi(v/R)$ and $B_i(v)=\eta(v)-\eta(v+i)$.
There are two cancellations in \eqref{eq:energy}. On each face
$\sum_{i\in\sigma} D_d\theta_{\sigma,i}(v)=0$ since its angles sum to
$\pi$. We may thus subtract any constant $c_d$ from $h_d$.
At a vertex $x$, the six incident faces are $(x-i)+\sigma$ with
$i\in\sigma$ and $\sigma\in\{\sigma_+,\sigma_-\}$. Hence
\[
 \sum_\sigma\sum_{i\in\sigma}D_d\theta_{\sigma,i}(x-i)
              =\Theta(x+d)-\Theta(x)=0,
               \qquad x\in Q_{2R}.
\]
Both vertices lie in $Q_{N-1}$, where flatness holds.
Multiply this identity by $\eta(x)(h_d(x)-c_d)$ and sum over $x,d$.
With $x=v+i$, the resulting zero sum has the cutoff $\eta(v+i)$.
Subtracting it from the energy sum with cutoff $\eta(v)$ gives
\begin{align}
 S(R)&\le\sum_v\eta(v)E(v)\notag\\
 &=\sum_{v,\sigma,d}\sum_{i\in\sigma}
        B_i(v)\big(h_d(v+i)-c_d\big)D_d\theta_{\sigma,i}(v).
 \label{eq:cancel}
\end{align}

To avoid estimating angle differences near a collapsed face, we
transfer $D_d$ to the other factors. Fix $\sigma,i,d$ and
put $$F(v)=B_i(v)(h_d(v+i)-c_d).$$ 
% extended by zero off the support
% of $B_i$. 
All sums below are over the finite support of the coefficients.
Summation by parts gives
\[
  \sum_v F(v)D_d\theta_{\sigma,i}(v)
       =\sum_v\big(F(v-d)-F(v)\big)\theta_{\sigma,i}(v),
\]
where
\begin{align*}
 F(v-d)-F(v)
   &=-B_i(v-d) D_dh_d(v+i-d)\\
   &\quad+\big(B_i(v-d)-B_i(v)\big)\big(h_d(v+i)-c_d\big).
\end{align*}
The first difference $B_i(v-d)$ is bounded by $C/R$ and the mixed
second difference $B_i(v-d)-B_i(v)$ by $C/R^2$. Both vanish on
$Q_{R-2}$, where all cutoff values are one, and outside $Q_{2R+2}$,
where they are zero. The shifted vertices $v+i-d$ and $v+i$ on this
support belong to $A_R$ since $R\ge16$.
Using $|\theta_{\sigma,i}|\le\pi$, we obtain
\begin{equation}\label{eq:afterparts}
 S(R)\le\frac{C}{R}\sum_{x\in A_R}P(x)
            +\frac{C}{R^2}\sum_d\sum_{x\in A_R}|h_d(x)-c_d|.
\end{equation}

{Next, we prove a Poincar\'e inequality on $A_R$ to control the second term above.} 
Take $c_d$ to be the average of $h_d$ on
$W_R=[R,2R]^2\cap\Z^2$. For $x\in A_R$ and $y\in W_R$ join $x$
to $y$ by two coordinate segments, first changing a coordinate of
$x$ of smaller absolute value (either one in case of equality). The unchanged coordinate has absolute
value at least $R/2$ on the first segment, and the already changed
coordinate is at least $R$ on the second. Thus the path stays in $A_R$.
In lattice coordinates, a horizontal edge at height $a$ can occur on the first segment
only if $x_2=a$, and on the second only if $y_2=a$. Each condition
leaves at most $CR^3$ choices for the other three coordinates.
The same count holds for a vertical edge. Telescoping and using
$\#W_R\ge R^2$ gives
\[
  \sum_{x\in A_R}|h_d(x)-c_d|
    \le\frac{1}{\#W_R}\sum_{x\in A_R,\,y\in W_R}|h_d(x)-h_d(y)|
    \le CR\sum_{x\in A_R}P(x).
\]
Substitution into \eqref{eq:afterparts} gives $S(R)\le(C/R)\sum_{A_R}P$.
Since $\#A_R\le CR^2$, the Cauchy--Schwarz inequality proves \eqref{eq:cutbound}.
\end{proof}

\subsection{Iteration over scales}
We can now sum the contraction on $A_R$. We stop the iteration before
the enlarged annulus reaches $Q_{R/4}$, so its energy is bounded by
the increment of $S$ across a single range of scales.

\begin{proposition}\label{prop:annulus}
There is $R_*\ge16$, depending only on the reference shape, such that
for integers $R\ge R_*$ with $4R+4\le N$,
\begin{equation}\label{eq:annulus}
       S(R)^2\le C\big(S(4R)-S(R/4)\big)+Ce^{-cR}.
\end{equation}
\end{proposition}
\begin{proof}
Take $R_*=16r$ with $r$ as in Proposition~\ref{prop:contraction} and
$m=\lfloor R/8\rfloor$. Since $m+r\le3R/16$,
\[
 A_R+Q_{m+r}\subset Q_{4R}\setminus Q_{R/4},\qquad
 A_R+Q_{m+r+2}\subset Q_{N-1}.
\]
Apply Corollary~\ref{cor:sum} to the right side of
\eqref{eq:cutbound}. The error $Cq^m\#A_R$ is bounded by $Ce^{-cR}$.
\end{proof}

\begin{proof}[Proof of Theorem~\ref{thm:quant}]
It suffices to treat $N$ larger than a constant depending on the
reference shape. For the remaining $N$ the conclusion follows from
\eqref{eq:bounds}, since $\lfloor\sqrt N\rfloor\le N-3$ for $N\ge8$.
Set
\[
 t=\lceil\sqrt N\rceil,\qquad
 r_j=2t\,16^j,\qquad
 J=\left\lfloor\log_{16}\frac{N-4}{2t}\right\rfloor,\qquad
 Y_j=S(r_j),\quad 0\le j\le J.
\]
The factor $16$ makes the inner and outer radii in
\eqref{eq:annulus} consecutive members of the sequence. Indeed, with
$R=4r_j$ and $j<J$ we have $R/4=r_j$ and $4R=r_{j+1}\le N-4$.
Since $S$ is nondecreasing, $Y_j\le S(R)$ and
\begin{equation}\label{eq:sequence}
          Y_j^2\le C(Y_{j+1}-Y_j)+C e^{-c r_j},
                    \qquad 0\le j<J.
\end{equation}
There are $J\asymp\log N$ such inequalities. We claim that
$Y_0\le C/J$. We may assume $Y_0>1/J$. Since $r_j\ge 2\sqrt N$,
the exponential term is at most $1/(2J^2)\le Y_j^2/2$ for large $N$.
Absorbing this error and dividing by $Y_jY_{j+1}>0$ gives
\[
    \frac{Y_j}{Y_{j+1}}\le
         C\left(\frac{1}{Y_j}-\frac{1}{Y_{j+1}}\right).
\]
On summing, the right side telescopes and the product of the ratios
on the left is $Y_0/Y_J$. The arithmetic--geometric mean inequality gives
\[
   \frac{C}{Y_0}\ge\sum_{j=0}^{J-1}\frac{Y_j}{Y_{j+1}}
        \ge J\left(\frac{Y_0}{Y_J}\right)^{1/J}\ge cJ.
\]
For the last inequality, \eqref{eq:bounds} gives $Y_J\le CN^2$,
so $(Y_J/Y_0)^{1/J}\le(CJN^2)^{1/J}$ is bounded because
$J\asymp\log N$. This proves the claim.

Finally take $A=Q_t$ and $m=\lfloor t/2\rfloor$ in
Corollary~\ref{cor:sum}. For large $N$ we have $t+m+r\le2t$ and the
required enlarged box lies in $Q_{N-1}$. Consequently
\[
       \sum_{x\in Q_{\sqrt N}}P(x)^2
             \le C t^2 q^{\lfloor t/2\rfloor}+C S(2t)
             \le \frac{C}{\log N}. \qedhere
\]
\end{proof}

\par\medskip
\noindent\textbf{Acknowledgements.}
B. Hua is supported by NSFC grant no.~12371056. P. Zhou was supported in part by the European Union
(ERC, GeoFEM, 101164551). Views and opinions expressed are however those
of the authors only and do not necessarily reflect those of the European Union or the European Research Council. Neither the European Union nor the granting authority can be held responsible for them.

\par\medskip
\noindent\textbf{Statement of AI Use.}
ChatGPT (OpenAI) was used under the direction of the authors to assist with exploring relevant research topics, English-language editing, and LaTeX formatting. The authors developed the mathematical ideas and results and take full responsibility for the content of the manuscript.

\bibliographystyle{plain}
\bibliography{Flat_Vertex_Scalings}

\end{document}